\documentclass[11pt]{article}

\usepackage[margin=1in]{geometry}
\usepackage[T1]{fontenc}
\usepackage{lmodern}
\usepackage{microtype}
\usepackage{amsmath,amssymb,amsthm,mathtools}
\usepackage{enumitem}
\usepackage[hidelinks]{hyperref}

\newtheorem{theorem}{Theorem}
\newtheorem{lemma}[theorem]{Lemma}
\newtheorem{proposition}[theorem]{Proposition}
\newtheorem{corollary}[theorem]{Corollary}
\theoremstyle{definition}

\theoremstyle{remark}
\newtheorem{remark}[theorem]{Remark}

\newcommand{\F}{\mathcal F}
\newcommand{\Fi}{\mathcal F_i}
\newcommand{\Fzero}{\mathcal F_0}
\newcommand{\Unif}{\operatorname{Unif}}
\newcommand{\Prob}{\mathbb P}
\newcommand{\Ent}{\mathsf H}
\newcommand{\hbin}{h}
\newcommand{\Cov}{\operatorname{Cov}}

\title{A Tilted Entropy Lemma for Union-Closed Families}
\author{Sepehr Jahangiri\thanks{Department of Electrical and Computer Engineering,
		University of Tehran. Email: \texttt{sjahangiri@ut.ac.ir}.}}
\date{}

\begin{document}
	\maketitle
	
	\begin{abstract}
		The entropy method of Gilmer, in the sharp form due to Sawin, shows that
		a finite union-closed family $\F$ has an element of frequency at least
		$\alpha=(3-\sqrt5)/2$. The proof compares two facts about independent
		samples $A,B$ from the \emph{uniform} measure on $\F$: the union
		$A\cup B$ has entropy at most $\log|\F|=\Ent(A)$, while Sawin's
		inequality forces $\Ent(A\cup B)>\Ent(A)$ if every element is rare.
		We observe that the uniform measure can be replaced by a one-parameter
		family of \emph{tilted} measures: fix a pivot element $i$ and sample from
		the fibre containing $i$ with probability $\beta$ and from the fibre not
		containing $i$ with probability $1-\beta$, uniformly within each fibre.
		An explicit scalar inequality $D_r(\beta)\ge0$, where $r$ is the
		frequency of $i$, certifies that the entropy comparison survives. Under it,
		some element $j$ satisfies
		$\beta\Prob(j\in X\mid i\in X)+(1-\beta)\Prob(j\in X\mid i\notin X)\ge\alpha$.
		Sawin's theorem is the single point $\beta=r$ of this family, and
		the admissible $\beta$ extend strictly below $r$. We also give a quantitative
		version, whose consequence is a finite-size correction
		$\alpha+0.07/\ln|\F|$ to the frequency bound, and a multi-pivot
		generalization. We explain why the method cannot move the constant $\alpha$
		itself.
	\end{abstract}
	
	\section{Introduction}
	
	A finite family $\F$ of sets is \emph{union-closed} if $S\cup T\in\F$
	whenever $S,T\in\F$. Frankl's conjecture asserts that a union-closed family
	containing a nonempty set has an element lying in at least half of its
	members. Gilmer's entropy method \cite{Gilmer2022} gave the first constant
	bound, and the sharp form of its key estimate, due to Sawin
	\cite{Sawin2023} (with independent proofs in
	\cite{AlweissHuangSellke2022,ChaseLovett2022,Pebody2022}), gives the
	constant
	\[
	\alpha:=\frac{3-\sqrt5}{2}\approx0.381966 .
	\]
	
	The argument has two halves. Let $A,B$ be independent samples from the
	uniform measure on $\F$. Union-closedness gives $A\cup B\in\F$, so
	$\Ent(A\cup B)\le\log|\F|=\Ent(A)$. On the other hand, if every element has
	frequency below $\alpha$, Sawin's theorem gives $\Ent(A\cup B)>\Ent(A)$.
	
	\paragraph{The observation.}
	Sawin's entropy inequality is a statement about \emph{arbitrary}
	distributions on subsets of a finite set. The uniform measure enters only
	through the first half, because it is the measure for which
	$\Ent(A\cup B)\le\Ent(A)$ is automatic. This raises a natural question:
	\emph{for which other measures $\mu$ on $\F$ can the comparison
		$\Ent(A\cup B)\le\Ent(A)$ still be certified?} A positive answer gives, for
	each such $\mu$, an element whose $\mu$-marginal is at least $\alpha$.
	
	We study the simplest nontrivial family. Fix a pivot element $i$ and write
	$\Fi=\{S\in\F:i\in S\}$ and $\Fzero=\{S\in\F:i\notin S\}$. For
	$\beta\in(0,1)$ let $\mu_\beta$ be the measure that picks $\Fi$ with
	probability $\beta$, $\Fzero$ with probability $1-\beta$, and then a
	uniform set inside the chosen fibre. The union of two independent samples
	lies in $\Fi$ with probability $2\beta-\beta^2$, so it is pushed toward
	$\Fi$, and the two fibres are uniform inside, which makes the entropy of
	the union easy to bound from above. The surplus of entropy that remains
	is an explicit function $D_r(\beta)$ of $\beta$ and of the uniform
	frequency $r$ of the pivot.
	
	\paragraph{Results.}
	\begin{enumerate}[label=(\roman*),leftmargin=*]
		\item \textbf{Tilted lemma} (Theorem~\ref{thm:main}). If $D_r(\beta)\ge0$,
		some element $j$ satisfies
		$\beta\Prob(j\in X\mid i\in X)+(1-\beta)\Prob(j\in X\mid i\notin X)\ge\alpha$.
		Taking $\beta=r$ gives Sawin's bound, because the left side then equals
		$\Prob(j\in X)$.
		\item \textbf{How small can $\beta$ be?} (Section~\ref{sec:range}). For fixed
		$\beta$ the admissible pivots are exactly those with $r\le\rho(\beta)$ for an
		explicit $\rho(\beta)>\beta$. Equivalently, for fixed $r$ the admissible
		tilts reach strictly below $r$. Numerically the smallest admissible tilt
		is about $0.68r$ to $0.76r$.
		\item \textbf{Quantitative form} (Theorem~\ref{thm:quant}). The
		entropy surplus $D_r(\beta)$ upgrades $\alpha$ to
		$\alpha+(1-\alpha)D_r(\beta)/\Ent(\mu_\beta)$. For $\beta=r$ this is a
		finite-size correction: every union-closed family with $N\ge2$ members has
		an element of frequency at least $\alpha+0.07/\ln N$
		(Corollary~\ref{cor:finite}).
		\item \textbf{Several pivots} (Theorem~\ref{thm:multi}). The same argument
		works for the partition of $\F$ by the membership pattern of any set of
		pivots.
		\item \textbf{A barrier} (Section~\ref{sec:limits}). Because Sawin's
		inequality is sharp, no argument of this kind based on independent
		sampling can improve the constant $\alpha$.
	\end{enumerate}
	
	We stress what this note is not: it does not improve the universal constant,
	which has been pushed slightly above $\alpha$ by dependent-sampling
	arguments (Section~\ref{sec:related}). Its content is a flexible family of
	entropy certificates attached to a pivot element, which refines how the
	$\alpha$-bound is obtained and may be a useful ingredient in combination
	with those stronger methods.
	
	\section{Preliminaries}
	
	All logarithms are natural. Write $\hbin(x)=-x\log x-(1-x)\log(1-x)$ for
	the binary entropy, with $0\log 0=0$, and $\Ent(Y)$ for the Shannon entropy
	of a finite-valued random variable $Y$. For a union-closed family $\F$ and
	a random set $X$ uniform on $\F$, the \emph{frequency} of an element $j$ is
	$\Prob(j\in X)$. We use $\alpha=(3-\sqrt5)/2$; note that $\alpha^2-3\alpha+1=0$,
	$2\alpha-\alpha^2=1-\alpha$, and hence $\hbin(2\alpha-\alpha^2)=\hbin(\alpha)$.
	
	\begin{theorem}[Sawin {\cite[Theorem~2]{Sawin2023}}]\label{thm:sawin}
		Let $A$ and $B$ be independent samples from a distribution on subsets of a
		finite set, and suppose $\Prob(k\in A)\le u$ for every element $k$, where
		$u\in(0,1)$. Then
		\[
		\Ent(A\cup B)\ \ge\ \lambda(u)\,\Ent(A),\qquad
		\lambda(u)=
		\begin{cases}
			\dfrac{\hbin(2u-u^2)}{\hbin(u)}, & u\le\alpha,\\[2ex]
			\dfrac{1-u}{1-\alpha}, & u\ge\alpha .
		\end{cases}
		\]
	\end{theorem}
	
	For $u\ge\alpha$ the constant is written $(1-u)\frac{2}{\sqrt5-1}$ in
	\cite{Sawin2023}, and $\frac{2}{\sqrt5-1}=\frac1{1-\alpha}$. The two
	branches agree at $u=\alpha$, where $\lambda=1$. For $0<u<\alpha$ we have
	$u<2u-u^2<1-u$, so $\hbin(2u-u^2)>\hbin(u)$ and $\lambda(u)>1$. Thus for
	$u<\alpha$ and $\Ent(A)>0$ the union has strictly larger entropy than $A$.
	Note that no assumption on $A$ beyond the marginal bound is made; in particular
	$A$ need not be uniform.
	
	\section{The tilted measure and the main lemma}\label{sec:main}
	
	Let $\F$ be a finite union-closed family, let $X$ be uniform on $\F$, and fix
	an element $i$ with
	\[
	0<r:=\Prob(i\in X)\le\tfrac12 .
	\]
	With $\Fi,\Fzero$ as above, $r=|\Fi|/|\F|$ and $|\Fi|\le|\Fzero|$; both
	fibres are nonempty. For $\beta\in(0,1)$ define
	\[
	\mu_\beta=\beta\,\Unif(\Fi)+(1-\beta)\,\Unif(\Fzero).
	\]
	Let $A\sim\mu_\beta$. Write $a_j=\Prob(j\in X\mid i\in X)$ and
	$b_j=\Prob(j\in X\mid i\notin X)$. Then
	\begin{equation}\label{eq:marginal}
		p_j(\beta):=\Prob(j\in A)=\beta a_j+(1-\beta)b_j,\qquad p_i(\beta)=\beta .
	\end{equation}
	Since $\mu_\beta$ is uniform inside each fibre,
	\begin{equation}\label{eq:HA}
		\Ent(A)=\hbin(\beta)+\beta\log|\Fi|+(1-\beta)\log|\Fzero|=:H_\beta .
	\end{equation}
	
	Let $A,B$ be independent with law $\mu_\beta$ and put $q=2\beta-\beta^2$.
	The union $A\cup B$ lies in $\Fi$ exactly when $i\in A$ or $i\in B$, which
	has probability $q$.
	
	\begin{lemma}\label{lem:union-upper}
		$\displaystyle \Ent(A\cup B)\le U_\beta:=\hbin(q)+q\log|\Fi|+(1-q)\log|\Fzero|.$
	\end{lemma}
	
	\begin{proof}
		Let $C=A\cup B$ and $W=\mathbf 1_{\{i\in C\}}$. Since $\F$ is union-closed,
		$C\in\F$, and $W=1$ iff $C\in\Fi$. By the chain rule
		$\Ent(C)=\Ent(W)+\Ent(C\mid W)$. Here $\Ent(W)=\hbin(q)$, and given $W=1$
		(resp.\ $W=0$) the variable $C$ is supported on $\Fi$ (resp.\ $\Fzero$), so its
		conditional entropy is at most $\log|\Fi|$ (resp.\ $\log|\Fzero|$).
	\end{proof}
	
	Subtracting and using $q-\beta=\beta(1-\beta)$ and
	$|\Fzero|/|\Fi|=(1-r)/r$, we obtain the \emph{entropy surplus}
	\begin{equation}\label{eq:D}
		H_\beta-U_\beta
		=\hbin(\beta)-\hbin(2\beta-\beta^2)+\beta(1-\beta)\log\frac{1-r}{r}
		=:D_r(\beta).
	\end{equation}
	It is positive when the uniform-in-fibre structure forces the union to carry
	less entropy than $A$. The first two terms are the entropy ``cost'' of the
	union's fibre label, which is negative for $\beta<\alpha$; the last term is
	the ``credit'' coming from the imbalance of the two fibres.
	
	\begin{theorem}[Tilted lemma]\label{thm:main}
		Let $\F$, $i$, $r$ be as above and let $\beta\in(0,1)$ satisfy
		$D_r(\beta)\ge0$. Then there is an element $j$ with
		\[
		\beta\,\Prob(j\in X\mid i\in X)+(1-\beta)\,\Prob(j\in X\mid i\notin X)\ \ge\ \alpha .
		\]
	\end{theorem}
	
	\begin{proof}
		Suppose not. Then $u:=\max_jp_j(\beta)<\alpha$, and $u\ge p_i(\beta)=\beta>0$.
		Also $\Ent(A)>0$, as $\mu_\beta$ charges two distinct sets. Theorem~\ref{thm:sawin} gives
		$\Ent(A\cup B)>\Ent(A)$. But Lemma~\ref{lem:union-upper} and \eqref{eq:D} give
		$\Ent(A\cup B)\le U_\beta=H_\beta-D_r(\beta)\le\Ent(A)$. This is a
		contradiction.
	\end{proof}
	
	Union-closedness is used only in Lemma~\ref{lem:union-upper}, to guarantee that
	$A\cup B$ again lies in one of the two fibres.
	
	\section{Which tilts are admissible}\label{sec:range}
	
	The point of the lemma is that it allows $\beta\ne r$. We first record the
	case $\beta=r$.
	
	\begin{lemma}\label{lem:Drr}
		For $0<r\le\frac12$,
		\[
		D_r(r)=(1-r)^2\log(1-r)+r(2-r)\log(2-r),
		\]
		and $r\mapsto D_r(r)$ is strictly increasing and positive on $(0,\frac12]$.
	\end{lemma}
	
	\begin{proof}
		Put $\beta=r$ in \eqref{eq:D} and expand; the terms in $\log r$ combine to
		$-r(2-r)\log r$ and cancel against the corresponding terms of $\hbin(2r-r^2)$.
		With $t=1-r\in[\frac12,1)$ the derivative of the right side with respect to
		$r$ equals $2t\log(1+1/t)-1$. The function $t\mapsto2t\log(1+1/t)$ is
		increasing, since its derivative is $2(\log(1+1/t)-\frac1{t+1})>0$, and equals
		$\log3>1$ at $t=\frac12$. So the derivative is positive on $(0,\frac12]$, and
		$D_0(0)=0$.
	\end{proof}
	
	\begin{corollary}[Sawin's bound]\label{cor:sawin}
		Every finite union-closed family containing a nonempty set has an element of
		frequency at least $\alpha$.
	\end{corollary}
	
	\begin{proof}
		If some element has frequency at least $\frac12$ we are done. Otherwise take
		any element $i$ with $0<r<\frac12$ (it exists, since some set is nonempty).
		By Lemma~\ref{lem:Drr}, $D_r(r)>0$, so Theorem~\ref{thm:main} applies with
		$\beta=r$, where $p_j(r)=r a_j+(1-r)b_j=\Prob(j\in X)$.
	\end{proof}
	
	\subsection{Fixing the tilt, varying the pivot}
	
	For fixed $\beta\in(0,\alpha)$ the dependence on $r$ is monotone:
	$D_r(\beta)$ is strictly decreasing in $r$, because only the factor
	$\log\frac{1-r}{r}$ depends on $r$ and its coefficient $\beta(1-\beta)$ is
	positive. Define
	\[
	g(\beta)=\frac{\hbin(2\beta-\beta^2)-\hbin(\beta)}{\beta(1-\beta)}
	\qquad\text{and}\qquad
	\rho(\beta)=\frac1{1+e^{g(\beta)}} .
	\]
	For $0<\beta<\alpha$ we have $\beta<2\beta-\beta^2<1-\beta$, hence
	$g(\beta)>0$ and $\rho(\beta)<\frac12$. Moreover $g(\alpha)=0$, $\rho(\alpha)=\frac12$.
	
	\begin{proposition}\label{prop:rho}
		Let $\beta\in(0,\alpha)$ and $r\in(0,\frac12]$. Then $D_r(\beta)\ge0$ if
		and only if $r\le\rho(\beta)$. Moreover $\rho(\beta)>\beta$.
	\end{proposition}
	
	\begin{proof}
		$D_r(\beta)\ge0$ iff $\log\frac{1-r}{r}\ge g(\beta)$ iff
		$\frac{1-r}{r}\ge e^{g(\beta)}$ iff $r\le\rho(\beta)$. For the last claim,
		Lemma~\ref{lem:Drr} gives $D_\beta(\beta)>0$, i.e.\ $\beta\le\rho(\beta)$ with
		strict inequality because $D_\beta(\beta)>0$ is strict.
	\end{proof}
	
	Thus a tilt $\beta$ is available for all pivots of frequency up to
	$\rho(\beta)$, which is larger than $\beta$ itself.
	
	\subsection{Fixing the pivot, varying the tilt}
	
	Now fix $r\in(0,\frac12)$. By Proposition~\ref{prop:rho}, $\beta$ is
	admissible iff $\rho(\beta)\ge r$, and $\beta=r$ is admissible with room to
	spare. Since $g(\beta)=-\log\beta+O(1)$ as $\beta\downarrow0$, we have
	$\rho(\beta)\to0$, so very small tilts are \emph{not} admissible.
	
	\begin{proposition}\label{prop:beta0}
		For $0<r<\frac12$ define
		$\beta_0(r)=\inf\{\beta'\in(0,r]:D_r\ge0\text{ on }[\beta',r]\}$.
		Then $0<\beta_0(r)<r$, $D_r(\beta_0(r))=0$, and $D_r\ge0$ on $[\beta_0(r),r]$;
		so Theorem~\ref{thm:main} holds for every tilt $\beta\in[\beta_0(r),r]$.
	\end{proposition}
	
	\begin{proof}
		$D_r(r)>0$ and $D_r$ is continuous, so $D_r>0$ near $r$ and $\beta_0(r)<r$. As
		$\beta\downarrow0$, $\rho(\beta)\to0$, so $D_r(\beta)<0$ for small $\beta$ and
		$\beta_0(r)>0$. Continuity gives $D_r(\beta_0)=0$.
	\end{proof}
	
	Numerically $g$ is decreasing on $(0,\alpha)$, in which case the admissible set is exactly
	$[\beta_0(r),\alpha)$. Table~\ref{tab:range} lists values computed in double
	precision.
	
	\begin{table}[ht]
		\centering
		\begin{tabular}{c|cccccccc}
			$\beta$ & 0.05 & 0.10 & 0.15 & 0.20 & 0.25 & 0.30 & 0.35 & $\alpha$\\
			$\rho(\beta)$ & 0.0725 & 0.1430 & 0.2114 & 0.2776 & 0.3417 & 0.4035 & 0.4631 & 0.5\\
		\end{tabular}
		
		\medskip
		\begin{tabular}{c|ccccccc}
			$r$ & 0.05 & 0.10 & 0.20 & 0.30 & 0.40 & 0.45 & 0.50\\
			$\beta_0(r)$ & 0.0343 & 0.0693 & 0.1416 & 0.2173 & 0.2971 & 0.3388 & $\alpha$\\
		\end{tabular}
		\caption{Numerical values of $\rho(\beta)$ (pivot frequencies admissible for
			the tilt $\beta$) and of $\beta_0(r)$ (the smallest admissible tilt for a
			pivot of frequency $r$). The ratio $\beta_0(r)/r$ lies between $0.68$ and
			$0.76$ on this range.}
		\label{tab:range}
	\end{table}
	
	\subsection{What a smaller tilt means}
	
	Let $\Cov(i,j)=\Cov(\mathbf 1_{\{i\in X\}},\mathbf 1_{\{j\in X\}})$. From
	$\Prob(j\in X)=ra_j+(1-r)b_j$ and \eqref{eq:marginal},
	\begin{equation}\label{eq:tilt}
		p_j(\beta)=\Prob(j\in X)+(\beta-r)(a_j-b_j)
		=\Prob(j\in X)+\frac{\beta-r}{r(1-r)}\Cov(i,j).
	\end{equation}
	So tilting by $\beta<r$ \emph{lowers} the marginals of elements positively
	correlated with the pivot and \emph{raises} those of negatively correlated
	elements, by an amount proportional to the covariance. This gives a
	structured reading of Theorem~\ref{thm:main}.
	
	\begin{corollary}[Dichotomy]\label{cor:dichotomy}
		Let $\beta\ne r$ be admissible, with $\beta<\alpha$, and let $j$ be the element
		given by Theorem~\ref{thm:main}. Then $j\ne i$, and
		\[
		(\beta-r)(a_j-b_j)\ \ge\ \alpha-\Prob(j\in X).
		\]
		Hence if $\Prob(j\in X)<\alpha$, then $\Cov(i,j)<0$ when $\beta<r$ and
		$\Cov(i,j)>0$ when $\beta>r$, and quantitatively
		$|a_j-b_j|\ge\dfrac{\alpha-\Prob(j\in X)}{|\beta-r|}$.
	\end{corollary}
	
	\begin{proof}
		$p_i(\beta)=\beta<\alpha\le p_j(\beta)$ shows $j\ne i$. The inequality is
		\eqref{eq:tilt} with $p_j(\beta)\ge\alpha$.
	\end{proof}
	
	Since $|a_j-b_j|\le1$, a witness with $\Prob(j\in X)<\alpha$ forces
	$|\beta-r|\ge\alpha-\Prob(j\in X)$. So each admissible tilt produces either an
	element that is already $\alpha$-frequent, or an element whose frequency
	deficit $\alpha-\Prob(j\in X)$ is compensated by a correlation with the pivot
	whose sign is dictated by the direction of the tilt.
	
	\section{A quantitative version}\label{sec:quant}
	
	Sawin's theorem has a second branch ($u\ge\alpha$), which we have not used.
	It turns the surplus $D_r(\beta)$ into a quantitative gain.
	
	\begin{theorem}\label{thm:quant}
		In the setting of Theorem~\ref{thm:main}, if $D_r(\beta)\ge0$ then
		\[
		\max_jp_j(\beta)\ \ge\ \alpha+(1-\alpha)\,\frac{D_r(\beta)}{H_\beta},
		\]
		where $H_\beta=\Ent(\mu_\beta)$ is given by \eqref{eq:HA}.
	\end{theorem}
	
	\begin{proof}
		Let $u=\max_jp_j(\beta)$. By Theorem~\ref{thm:main}, $u\ge\alpha$. Theorem~\ref{thm:sawin}
		and Lemma~\ref{lem:union-upper} give
		\[
		\frac{1-u}{1-\alpha}\,H_\beta\ \le\ \Ent(A\cup B)\ \le\ U_\beta
		=H_\beta-D_r(\beta).
		\]
		(If $u=1$ there is nothing to prove, since $D_r(\beta)\le H_\beta$ because
		$U_\beta\ge0$.) Dividing by $H_\beta>0$ and rearranging gives
		$u\ge1-(1-\alpha)(1-D_r(\beta)/H_\beta)=\alpha+(1-\alpha)D_r(\beta)/H_\beta$.
	\end{proof}
	
	For $\beta=r$ the measure $\mu_r$ is the uniform measure on $\F$, $H_r=\ln N$
	where $N=|\F|$, and $p_j(r)=\Prob(j\in X)$. We obtain a finite-size
	improvement of Corollary~\ref{cor:sawin}. Put
	\[
	c_0:=D_\alpha(\alpha)=(1-\alpha)^2\ln(1-\alpha)+\alpha(2-\alpha)\ln(2-\alpha)
	\approx0.1136,
	\qquad (1-\alpha)c_0\approx0.0702 .
	\]
	
	\begin{corollary}[Finite-size correction]\label{cor:finite}
		Every union-closed family with $N\ge2$ members has an element of frequency at
		least
		\[
		\alpha+\frac{(1-\alpha)c_0}{\ln N}\ \approx\ 0.38197+\frac{0.0702}{\ln N}.
		\]
	\end{corollary}
	
	\begin{proof}
		Let $f$ be the maximal frequency. For $N\ge2$ the bound is below
		$\alpha+0.1013<\frac12$, so we may assume $f<\frac12$; also $f>0$. Take $i$
		attaining $f$, so $r=f$, and $\beta=r$. Theorem~\ref{thm:quant} gives
		$f\ge\alpha+(1-\alpha)D_f(f)/\ln N$. By Corollary~\ref{cor:sawin}, $f\ge\alpha$,
		and by Lemma~\ref{lem:Drr}, $D_f(f)\ge D_\alpha(\alpha)=c_0$.
	\end{proof}
	
	The mechanism is simple: the union of two independent uniform samples is
	\emph{not} uniform on $\F$ since it falls in $\Fi$ with probability
	$2r-r^2>r$, and Theorem~\ref{thm:quant} converts this entropy defect into a gain
	over $\alpha$. The correction vanishes as $N\to\infty$, so it does not
	affect the asymptotic constant. As a consistency check, for $\F=\{\emptyset,\{1\}\}$ (where the conjecture is
	tight, with $f=\frac12$) the corollary gives $0.483\le\frac12$, and
	Theorem~\ref{thm:quant} with the exact value $D_{1/2}(1/2)$ gives $0.4986\le\frac12$.
	
	Choosing the pivot as a most frequent element is natural here, because
	$r\mapsto D_r(r)$ is increasing (Lemma~\ref{lem:Drr}): the most frequent
	element has the largest entropy surplus.
	
	\section{Using several pivots}\label{sec:multi}
	
	The argument does not need a single pivot. Let $T=\{i_1,\dots,i_k\}$ be a
	set of pivot elements. For $\sigma\subseteq T$ let
	$\F_\sigma=\{S\in\F:S\cap T=\sigma\}$ and let $\Sigma$ be the set of
	$\sigma$ with $\F_\sigma\ne\emptyset$. Union-closedness gives
	$\sigma\cup\sigma'\in\Sigma$ for $\sigma,\sigma'\in\Sigma$ and
	$S\cup S'\in\F_{\sigma\cup\sigma'}$ for $S\in\F_\sigma,\ S'\in\F_{\sigma'}$.
	
	For a probability vector $w$ on $\Sigma$ define the measure
	\[
	\mu_w=\sum_{\sigma\in\Sigma}w_\sigma\,\Unif(\F_\sigma),
	\]
	and let $w^{(2)}$ be the law of $\sigma\cup\sigma'$ for independent
	$\sigma,\sigma'\sim w$, i.e.\ $w^{(2)}_\tau=\sum_{\sigma\cup\sigma'=\tau}w_\sigma w_{\sigma'}$. Set
	\[
	H_w=\Ent(w)+\sum_\sigma w_\sigma\log|\F_\sigma|,\qquad
	U_w=\Ent(w^{(2)})+\sum_\tau w^{(2)}_\tau\log|\F_\tau|,\qquad
	\Delta_w=H_w-U_w .
	\]
	Here $H_w=\Ent(\mu_w)$ and $U_w$ is the entropy of the fibre-uniform measure
	with pattern law $w^{(2)}$. For $k=1$ and $w=(1-\beta,\beta)$ this is the
	previous setting and $\Delta_w=D_r(\beta)$.
	
	\begin{theorem}\label{thm:multi}
		Let $\mu_w$ be a measure as above with $\Ent(\mu_w)>0$ and $\Delta_w\ge0$.
		Then there is an element $j$ with
		\[
		\sum_\sigma w_\sigma\,\Prob(j\in X\mid X\in\F_\sigma)\ \ge\ \alpha+(1-\alpha)\frac{\Delta_w}{H_w}\ \ge\ \alpha .
		\]
	\end{theorem}
	
	\begin{proof}
		Let $A,B$ be independent with law $\mu_w$ and $C=A\cup B$. The pattern
		$C\cap T$ equals $\sigma_A\cup\sigma_B$ and has law $w^{(2)}$; conditioned on
		it being $\tau$, $C\in\F_\tau$. By the chain rule and the bound
		$\Ent\le\log|\text{support}|$, $\Ent(C)\le U_w=H_w-\Delta_w$. Let $u$ be the
		maximal marginal of $\mu_w$. If $u<\alpha$, Theorem~\ref{thm:sawin} gives
		$\Ent(C)>H_w$, contradicting $\Delta_w\ge0$. So $u\ge\alpha$, and the second
		branch gives $\frac{1-u}{1-\alpha}H_w\le H_w-\Delta_w$, which is the claim
		(if $u=1$ it is trivial, as $\Delta_w\le H_w$).
	\end{proof}
	
	Theorem~\ref{thm:main} and Theorem~\ref{thm:quant} are the case $k=1$. For
	$w_\sigma=|\F_\sigma|/|\F|$ the measure $\mu_w$ is uniform on $\F$, and
	$\Delta_w=\log|\F|-U_w\ge0$ automatically, since $U_w$ is the entropy of a
	measure on $\F$. Other choices of $w$ have to be checked, but the check is a
	finite computation in the $2^k$ numbers $w_\sigma$ and $|\F_\sigma|$.
	
	\begin{remark}[Combinatorial reading]
		Applying Theorem~\ref{thm:main} to every pivot $i$ of frequency $r_i<\frac12$
		and every admissible $\beta$ yields a directed graph on the ground set in
		which each such $i$ points to a witness $j(i,\beta)\ne i$, with the
		correlation structure described in Corollary~\ref{cor:dichotomy}. One can
		also build the pivot set greedily: take $i_1$ most frequent in $\F$, then
		$i_2$ most frequent in $\Fi$ or in $\Fzero$, and so on, so that the atoms
		$\F_\sigma$ are as unbalanced as the structure allows. We make no claim here
		about what these constructions give beyond Theorem~\ref{thm:multi}.
	\end{remark}
	
	\section{Limits and open directions}\label{sec:limits}
	
	\paragraph{The constant $\alpha$ is a barrier for independent sampling.}
	Sawin shows that Theorem~\ref{thm:sawin} is sharp for every $u$
	\cite[Examples~4--5]{Sawin2023}. For instance, take $\F=2^{[n]}$ (union-closed)
	and let $A$ include each element independently with probability $u>\alpha$.
	Then $\Ent(A)=n\hbin(u)$ while $A\cup B$ includes each element independently
	with probability $2u-u^2>1-u$, so $\Ent(A\cup B)=n\hbin(2u-u^2)<\Ent(A)$.
	Thus for measures with a marginal above $\alpha$ the entropy of an independent
	union can decrease. Theorem~\ref{thm:quant} makes this precise: the gain over
	$\alpha$ is proportional to $D_r(\beta)/H_\beta$, and for a fixed pivot
	frequency $r$ this ratio is $O(1/\ln|\F|)$ since $D_r(\beta)$ stays bounded
	while $H_\beta$ grows. This is why Corollary~\ref{cor:finite} is only a
	finite-size effect.
	
	\paragraph{Where a gain could come from.}
	Two regimes escape the barrier.
	(a) \emph{Very unbalanced fibres}: if $|\Fi|=|\F|^{c}$ with $c<1$, then
	$\log\frac{1-r}{r}\approx(1-c)\ln|\F|$ and $D_r(\beta)/H_\beta$ is of constant
	order. But then $\Fi$ is tiny compared with $\Fzero$, which is itself a
	union-closed family, and the lemma is largely a statement about $\Fzero$ with
	a small admixture of other sets; we do not see how to turn this regime into a
	bound for $\F$.
	(b) \emph{Dependent couplings}. The improvements beyond $\alpha$ all replace
	independent sampling by a coupling of $A$ and an auxiliary copy; see
	Section~\ref{sec:related}. For such a coupling, the union $A\cup C$ has a
	different law on the two fibres, and one would need the fibre-based upper
	bound of Lemma~\ref{lem:union-upper} to be recomputed with the new fibre
	probability. Whether the tilt $\beta$ can be used as an additional parameter
	in these optimizations is open. Relatedly, Sawin asks whether every
	measure with all marginals below $\frac12$ admits a (not necessarily
	independent) coupling with $\Ent(A\cup B)>\Ent(A)$
	\cite[Question~9]{Sawin2023}; a positive answer would imply Frankl's
	conjecture.
	
	\section{Related work}\label{sec:related}
	
	Gilmer \cite{Gilmer2022} introduced the entropy method and proved the
	constant $0.01$; the statement that entropy grows under independent union
	for arbitrary distributions with small marginals is already his Theorem~1.
	The constant $\alpha$ was obtained independently by Alweiss, Huang and
	Sellke \cite{AlweissHuangSellke2022}, Chase and Lovett
	\cite{ChaseLovett2022}, Sawin \cite{Sawin2023} and Pebody \cite{Pebody2022};
	Sawin's contribution includes the sharp form we use, together with the
	observation that it is optimal for independent sampling.
	
	Sawin also sketched how a dependent coupling could give a constant strictly
	above $\alpha$. This was made explicit by Yu \cite{Yu2023} and Cambie
	\cite{Cambie2022}, who obtained about $0.38234$. Liu \cite{Liu2023}
	introduced conditionally i.i.d.\ couplings and reported about $0.38271$ under
	numerically verified hypotheses. Two very recent preprints report further
	improvements to about $0.38288525$: Costa and Sadhu \cite{CostaSadhu2026}
	and Jiang \cite{Jiang2026}; the latter also contains a global-coupling
	correction depending on the family size. Our finite-size term in Corollary~\ref{cor:finite}
	is of a different nature and is obtained from independent sampling alone.
	
	The idea of studying non-uniform distributions on union-closed families
	appears in Zargar \cite{Zargar2023}, who considers Boltzmann-type weights
	depending on $|A|$; the weights here depend instead on membership of a pivot
	element. For background on the conjecture see the survey of Bruhn and
	Schaudt \cite{BruhnSchaudt2015}.
	
	\section*{Acknowledgments and use of AI tools}
	The main lemma (Theorem~\ref{thm:main}) and its proof are due to the author. AI language models were used as assistants: ChatGPT (OpenAI) was used to produce an initial LaTeX draft of the manuscript, and Claude (Anthropic) was	used to revise the exposition, and run numerical sanity checks. These tools are not authors. The author has
	read and verified all statements and proofs, checked the references, and takes full responsibility for the content of this paper, including any errors.

\end{document}